\documentclass[11pt,reqno]{amsart}
\usepackage[margin=1in]{geometry}
\usepackage{amsmath,amssymb,mathtools}
\usepackage[hidelinks]{hyperref}
\newtheorem{theorem}{Theorem}[section]
\newtheorem{corollary}[theorem]{Corollary}
\newtheorem{proposition}[theorem]{Proposition}
\newtheorem{lemma}[theorem]{Lemma}
\newcommand{\R}{\mathbb R}
\newcommand{\Z}{\mathbb Z}
\newcommand{\N}{\mathbb N}
\newcommand{\Leb}{\operatorname{Leb}}
\newcommand{\Sing}{\operatorname{Sing}}
\newcommand{\diag}{\operatorname{diag}}
\newcommand{\covol}{\operatorname{covol}}
\newcommand{\dist}{\operatorname{dist}}
\newcommand{\E}{\mathbb E}
\newcommand{\PP}{\mathbb P}
\newcommand{\la}{\lambda_1}
\newcommand{\ls}{\lambda_1^*}
\newcommand{\EP}{E^{\ell}_{\psi}}
\title[Weighted singularity and escape of mass]
{Dimension spectra of weighted singularity and escape of mass}
\author{Shahriar Mirzadeh}
\address{Department of Mathematics, Brandeis University, 415 South Street, Waltham, MA 02453, USA}
\email{shahmir@brandeis.edu}
\begin{document}
\begin{abstract}
We determine the joint Hausdorff and packing dimension spectra
of the lower and upper escape proportions for the diagonal
lattice flow associated with weighted simultaneous Diophantine
approximation in $\R^d$, $d\geq2$. For every
$0\leq\alpha\leq\beta\leq1$, we prove that the set of parameters
with lower escape proportion $\alpha$ and upper escape proportion
$\beta$ has Hausdorff dimension $d-\beta/(1+w_1)$ and packing
dimension $d-\alpha/(1+w_1)$, where $w_1$ is the largest weight.
Both formulas remain valid after removing the weighted singular
vectors. In particular, we establish that the packing dimension
of the weighted singular vectors and both the Hausdorff and packing
dimensions of the weighted singular-on-average vectors are equal
to $d-(1+w_1)^{-1}$.

We further prove that, for every measurable function
$\psi(t)\to\infty$ with $\psi(t)=o(t)$, the same joint spectra
hold for escape at the moving threshold $e^{-\psi(t)}$, for both
the primal and dual shortest-vector lengths, with both dimensions
attained on a common subset of nonsingular vectors.
The upper bounds are obtained by counting rational approximations
at prescribed scales, and the lower bounds by constructing cusp
excursions in thin parameter slabs with compact returns provided
by quantitative nondivergence.
\end{abstract}
\maketitle
\section{Introduction}
Weighted singular vectors correspond to divergent trajectories
of diagonal flows on the space of unimodular lattices. More
generally, trajectories may escape to infinity for a positive
proportion of time without diverging. We determine the Hausdorff
and packing dimensions of the joint level sets of the lower and
upper escape proportions.

Fix $d\geq2$ and weights $w_1\geq\cdots\geq w_d>0$ with
$\sum_i w_i=1$. For a column vector $x\in\R^d$, consider the
trajectory $\Lambda_t(x)=g_tu(x)\Z^{d+1}$ in the space
$X=\mathrm{SL}_{d+1}(\R)/\mathrm{SL}_{d+1}(\Z)$ of unimodular
lattices, where
\[
 g_t=\diag(e^{w_1t},\ldots,e^{w_dt},e^{-t}),
 \qquad u(x)=\begin{pmatrix}I_d&x\\0&1\end{pmatrix}.
\]
Write $\la(\Lambda)$ for the length of a shortest nonzero
vector in the supremum norm. By Mahler's criterion, the sets
$K_\delta=\{\Lambda:\la(\Lambda)\geq\delta\}$ exhaust $X$ by
compact sets as $\delta\downarrow0$. Thus the set $\Sing(w)$
of weighted singular vectors consists of the parameters $x$
for which $\la(\Lambda_t(x))\to0$.

Let
$A_{T,\delta}(x)=T^{-1}\int_0^T
\mathbf1_{\{\la(\Lambda_t(x))<\delta\}}\,dt$
be the proportion of time spent outside $K_\delta$ up to time
$T$. Define the lower and upper escape proportions by
\begin{equation}\label{eq:P}
 P_-(x)=\lim_{\delta\downarrow0}\liminf_{T\to\infty}
 A_{T,\delta}(x),\qquad
 P_+(x)=\lim_{\delta\downarrow0}\limsup_{T\to\infty}
 A_{T,\delta}(x).
\end{equation}
The outer limits exist by monotonicity, and
$0\leq P_-(x)\leq P_+(x)\leq1$. Put
$E(\alpha,\beta)=\{x\in\R^d:P_-(x)=\alpha,\ P_+(x)=\beta\}$.
Throughout, Hausdorff and packing dimensions are taken in the
Euclidean metric.

\newpage
\begin{theorem}[Joint escape spectrum]\label{thm:joint}
For every $0\leq\alpha\leq\beta\leq1$,
\[
 \dim_HE(\alpha,\beta)=d-\frac{\beta}{1+w_1},\qquad
 \dim_PE(\alpha,\beta)=d-\frac{\alpha}{1+w_1}.
\]
Both equalities remain valid for
$E(\alpha,\beta)\setminus\Sing(w)$.
\end{theorem}

In particular, $E(0,1)$ has full packing dimension and
Hausdorff dimension $d-(1+w_1)^{-1}$.
The condition $P_-(x)=1$ is equivalent to
$A_{T,\delta}(x)\to1$ for every $\delta>0$, that is,
divergence on average. We write
$\Sing_{\mathrm{av}}(w)=E(1,1)$ for the set of weighted
singular-on-average vectors.

\smallskip\noindent\emph{Weighted singularity.}
In Diophantine terms, $x\in\Sing(w)$ if and only if for
every $\varepsilon>0$ and all sufficiently large $Q$
there exist $p\in\Z^d$ and $q\in\N$ such that
\begin{equation}\label{eq:sing}
 q\leq Q,\qquad
 |qx_i-p_i|\leq(\varepsilon/Q)^{w_i}
 \quad(1\leq i\leq d).
\end{equation}
Indeed, the vector $g_tu(x)(-p,q)$ has coordinates
$e^{w_it}(qx_i-p_i)$ and $e^{-t}q$.
Given $0<\delta<1$, applying \eqref{eq:sing} at
$Q=\delta e^t$ with $(\varepsilon/\delta)^{w_i}\leq\delta$
for every $i$ gives $\la(\Lambda_t(x))\leq\delta$.
Conversely, if $\la(\Lambda_{\log Q}(x))<\delta<1$ and
$Q\geq1$, then, after changing signs if necessary,
there exist $p\in\Z^d$ and $0<q<\delta Q$ with
$|qx_i-p_i|<\delta Q^{-w_i}$. These satisfy
\eqref{eq:sing} whenever
$\delta\leq\min_i\varepsilon^{w_i}$.

The Hausdorff dimension of singular vectors was computed
by Cheung \cite{Cheung} in dimension two and by
Cheung--Chevallier \cite{CC} in arbitrary dimension
for equal weights. Liao, Shi, Solan and Tamam \cite{LSST}
established the corresponding formula for unequal weights
in dimension two. For general weights, the lower bound
of Kim--Park \cite{KP} and the upper bound of
Yang--Zhu \cite{YZ} give
\begin{equation}\label{eq:known}
 \dim_H\Sing(w)=d-\frac{1}{1+w_1}.
\end{equation}
In their revised preprint \cite{YZrev}, Yang--Zhu also obtain sharp
convergence rates for the Hausdorff dimension of weighted
Dirichlet-improvable sets.
The sharp upper bound was previously claimed by Aggarwal
and Ghosh \cite{AGhaus} in a subsequently withdrawn preprint.
The upper bound in \eqref{eq:known} also follows from our
finite-time covering estimate in Theorem~\ref{thm:cover}.

For unweighted matrices, Kadyrov, Kleinbock, Lindenstrauss
and Margulis \cite{KKLM} obtained dimension upper bounds
for escape on average, and Das, Fishman, Simmons and
Urba\'nski \cite[Theorem~3.11]{DFSU} computed both
Hausdorff and packing dimension spectra of the lower
escape proportion. In the weighted setting, the packing
dimension bound of Aggarwal and Ghosh
\cite[Theorem~1.6]{AG} specializes for column vectors to
\[
 \dim_P\{P_-\geq\rho\}
 \leq d-\frac{\rho dw_d}{1+w_1}.
\]
The following corollary gives the exact value, improving
this bound whenever $\rho>0$ and the weights are unequal.
In particular, it determines the packing dimension of
weighted singular vectors.

\begin{corollary}[Marginal spectra]\label{cor:marg}
For each $\rho\in[0,1]$, the sets in each row have
the indicated dimensions:
\[
\begin{array}{c|cc}
\text{Sets}&\text{Hausdorff dimension}&\text{Packing dimension}\\\hline
\{P_-=\rho\},\ \{P_-\geq\rho\}
 &d-\rho/(1+w_1)&d-\rho/(1+w_1)\\
\{P_+=\rho\},\ \{P_+\geq\rho\}
 &d-\rho/(1+w_1)&d
\end{array}
\]
The same formulas hold after removing $\Sing(w)$.
In particular,
\[
 \dim_P\Sing(w)
 =\dim_H\Sing_{\mathrm{av}}(w)
 =\dim_P\Sing_{\mathrm{av}}(w)
 =d-\frac{1}{1+w_1}.
\]
Both dimensions of $\Sing_{\mathrm{av}}(w)$ remain unchanged
after removing $\Sing(w)$.
\end{corollary}

\smallskip\noindent\emph{Escape at a moving threshold.}
In \eqref{eq:P}, the time limits are taken at a fixed
threshold $\delta$ before sending $\delta$ to zero.
We also determine the joint spectra when the threshold
tends to zero along the trajectory.

Fix a measurable function $\psi:[0,\infty)\to(0,\infty)$
satisfying
\begin{equation}\label{eq:psi}
 \psi(t)\longrightarrow\infty,\qquad
 \psi(t)=o(t)\quad(t\to\infty).
\end{equation}
Write $\Lambda^*$ for the dual lattice and
$\ls(\Lambda)=\la(\Lambda^*)$. For $\ell=\la,\ls$, put
\[
 A_T^{\psi,\ell}(x)=\frac1T\int_0^T
 \mathbf1_{\{\ell(\Lambda_t(x))<e^{-\psi(t)}\}}\,dt,
\]
and define
\[
 P_-^{\psi,\ell}(x)=\liminf_{T\to\infty}A_T^{\psi,\ell}(x),
 \qquad
 P_+^{\psi,\ell}(x)=\limsup_{T\to\infty}A_T^{\psi,\ell}(x).
\]
Let $\EP(\alpha,\beta)=
\{x\in\R^d:P_-^{\psi,\ell}(x)=\alpha,\
P_+^{\psi,\ell}(x)=\beta\}$.

\begin{theorem}[Escape at sublinear cusp depths]\label{thm:moving}
For every $\psi$ satisfying \eqref{eq:psi} and every
$0\leq\alpha\leq\beta\leq1$, the sets
$E_\psi^{\la}(\alpha,\beta)$ and
$E_\psi^{\ls}(\alpha,\beta)$ have Hausdorff dimension
$d-\beta/(1+w_1)$ and packing dimension $d-\alpha/(1+w_1)$.
The same dimensions are attained by the common subset
\[
 \big(E(\alpha,\beta)\cap E_\psi^{\la}(\alpha,\beta)
 \cap E_\psi^{\ls}(\alpha,\beta)\big)\setminus\Sing(w).
\]
\end{theorem}

By duality, our results also apply to weighted approximation
of a single linear form in $d$ variables. The corresponding
trajectory for the row vector $x^T$ is
\[
 \widetilde\Lambda_t(x)
 =\diag(e^t,e^{-w_1t},\ldots,e^{-w_dt})
 \begin{pmatrix}1&-x^T\\0&I_d\end{pmatrix}\Z^{d+1}.
\]
Up to a permutation of coordinates, this is the dual of
$\Lambda_t(x)$, so
$\la(\widetilde\Lambda_t(x))=\ls(\Lambda_t(x))$.

\begin{corollary}[Weighted linear forms]\label{cor:dual}
For the weighted linear-form trajectories, the joint spectra
are given by Theorems~\ref{thm:joint} and \ref{thm:moving},
and the fixed-threshold marginal spectra by
Corollary~\ref{cor:marg}. All these dimensions remain
unchanged after removing the parameters whose linear-form
trajectories diverge.
\end{corollary}

\smallskip\noindent\emph{An application to inhomogeneous approximation.}
For $x\in\R^d$ and $\varepsilon>0$, let
\[
 \operatorname{Bad}_x^w(\varepsilon)=
 \left\{b\in\R^d:
 \liminf_{\substack{q\in\Z\\ |q|\to\infty}}
 |q|\max_{1\leq i\leq d}
 \|qx_i-b_i\|_{\R/\Z}^{1/w_i}\geq\varepsilon\right\},
\]
where $\|s\|_{\R/\Z}=\min_{p\in\Z}|s-p|$.
Consider the exceptional set
\[
 \mathcal B_w=\{x\in\R^d:
 \dim_H\operatorname{Bad}_x^w(\varepsilon)=d
 \text{ for some }\varepsilon>0\}.
\]
By the characterization of Kim, Kim and Lim
\cite[Theorem~1.3]{KKL}, we have
$\mathcal B_w=\Sing_{\mathrm{av}}(w)$, as explained in
Section~\ref{sec:lower}. Thus Corollary~\ref{cor:marg}
gives the following.

\begin{corollary}[Inhomogeneous approximation]\label{cor:inhom}
We have
\[
 \dim_H\mathcal B_w=\dim_P\mathcal B_w
 =d-\frac{1}{1+w_1}.
\]
Both equalities remain valid for
$\mathcal B_w\setminus\Sing(w)$.
\end{corollary}

\smallskip\noindent\emph{Finite-time covering and outline of the proofs.}
The dimension upper bounds follow from a sharp finite-time
covering estimate at the scales of the diagonal flow. Put
\begin{equation}\label{eq:a}
 a_i=1+w_i,\qquad a_1\geq\cdots\geq a_d>1,\qquad
 \sum_{i=1}^d a_i=d+1.
\end{equation}
For $F\subset\R^d$, let $N_T(F)$ be the minimum number
of axis-parallel rectangles with side lengths $e^{-a_iT}$
needed to cover $F$. Put
$E_T(\rho,\delta)=\{x\in[0,1]^d:A_{T,\delta}(x)\geq\rho\}$.

\begin{theorem}[Finite-time covering]\label{thm:cover}
For every $\eta>0$ there exist $\delta_0>0$ and $C>0$
such that
\begin{equation}\label{eq:cover}
 N_T(E_T(\rho,\delta))\leq Ce^{(d+1-\rho+\eta)T}
\end{equation}
for all $T\geq1$, $0\leq\rho\leq1$ and
$0<\delta\leq\delta_0$. For every $0\leq\rho<1$,
\begin{equation}\label{eq:sharp}
 \lim_{\delta\downarrow0}\liminf_{T\to\infty}
 \frac{\log N_T(E_T(\rho,\delta))}{T}
 =\lim_{\delta\downarrow0}\limsup_{T\to\infty}
 \frac{\log N_T(E_T(\rho,\delta))}{T}
 =d+1-\rho.
\end{equation}
For $\rho=1$, we have $E_T(1,\delta)=\varnothing$
for every $T>0$ and $0<\delta<1$.
\end{theorem}

\smallskip\noindent\emph{Outline of the proof.}
For the upper bounds, we extend the rational counting estimate
of Yang--Zhu \cite[Appendix~A]{YZ} to prescribed scales with
arbitrary gaps. In Section~\ref{sec:upper}, we use this estimate
to show that the set of parameters whose trajectories spend
at least $\rho T$ units of time outside a sufficiently large
compact set has measure at most $e^{-\rho T}$, up to a small
exponential error. Covering this set by rectangles at the
scales of the diagonal flow and then passing to cubes of side
$e^{-a_1T}$ gives the dimension drop $\rho/a_1$.

For the lower bounds, Section~\ref{sec:segments} constructs
two types of orbit segments with endpoints in a fixed compact
set, spending most of their time near infinity and away from
infinity, respectively. The first type is obtained by keeping
a suitable dual lattice vector short, while compact endpoints
are ensured by quantitative nondivergence. In
Section~\ref{sec:concat}, we concatenate these segments to
realize the prescribed lower and upper escape proportions
$\alpha$ and $\beta$, simultaneously for fixed and moving
thresholds.

The main step in the dimension lower bounds is the measure
estimate in Section~\ref{sec:mass}. The parameter sets
corresponding to excursions of length $L$ have volume
comparable to $e^{-L}$, and their sections along the first
coordinate have length $O(e^{-L})$. This geometry,
together with the expansion rate $a_1$ of the first coordinate,
yields a probability measure $\mu$ satisfying
\[
 \mu(B(z,e^{-t}))
 \leq\exp\bigl(-dt+S(t/a_1)+o(t)\bigr),
\]
where $S(T)$ is the total time assigned to excursions up to
time $T$. The Hausdorff and packing lower bounds then follow
from the upper and lower limits of $S(T)/T$, respectively.

\smallskip\noindent\emph{AI declaration.}
ChatGPT 6.2 was used as an auxiliary tool to check selected calculations and
mathematical arguments and to improve the exposition. The author independently reviewed
and verified the mathematical content and takes full responsibility for the manuscript.

\section{Upper bounds}\label{sec:upper}

We derive the covering and dimension bounds from the occupation
estimate below, which is proved in
Sections~\ref{subsec:count}--\ref{subsec:occupationproof}
by counting rational approximations at prescribed scales.
We write $A\ll B$ if $A\leq CB$, and $A\asymp B$ if
$A\ll B$ and $B\ll A$. Constants may depend on the dimension
and weights, with additional dependencies indicated by subscripts.
We use the conjugation formula
\begin{equation}\label{eq:D}
 D_t=\diag(e^{a_1t},\ldots,e^{a_dt}),\qquad
 g_tu(z)g_t^{-1}=u(D_tz).
\end{equation}

\subsection{Cusp occupation}
\begin{proposition}[Exponential occupation estimate]\label{prop:upper}
For every $\eta>0$ there exist $\delta_*>0$ and $C>0$ such that
\begin{equation}\label{eq:occupation}
 \Leb(E_T(\rho,\delta))\leq Ce^{(-\rho+\eta)T}
\end{equation}
for all $T\geq1$, $0\leq\rho\leq1$ and $0<\delta\leq\delta_*$.
\end{proposition}

\subsection{From occupation to covering}
\begin{proof}[Proof of Theorem \ref{thm:cover}]
\emph{Upper bound.}
By continuity of the shortest-vector length, the cusp indicator
is Borel in $(t,x)$, and hence the occupation sets are Borel.
Fix $\eta>0$ and set $\delta_0=\delta_*/2$, where $\delta_*$
is given by Proposition~\ref{prop:upper}.

Partition $[0,1]^d$ into cells with $i$th side length
$1/\lceil e^{a_iT}\rceil$. For $x,x'$ in the same cell and
$0\leq t\leq T$, \eqref{eq:D} gives
$\Lambda_t(x')=u(z)\Lambda_t(x)$, where
$z=D_t(x'-x)$ satisfies $|z_i|\leq e^{-a_i(T-t)}\leq1$.
Since $u(z)$ has supremum-norm operator norm at most two,
we have $\la(\Lambda_t(x'))\leq2\la(\Lambda_t(x))$.
Thus every cell meeting $E_T(\rho,\delta)$ is contained
in $E_T(\rho,2\delta)$.

By \eqref{eq:a}, each cell has volume at least
$2^{-d}e^{-(d+1)T}$. Since the cells have disjoint interiors,
their number meeting $E_T(\rho,\delta)$ is at most
\[
 2^d e^{(d+1)T}\Leb(E_T(\rho,2\delta))
 \ll_{d,w,\eta} e^{(d+1-\rho+\eta)T}
 \qquad(0<\delta\leq\delta_0).
\]
Each cell fits inside a rectangle with side lengths
$e^{-a_iT}$, proving \eqref{eq:cover}.

\medskip\noindent\emph{Sharpness.}
Fix $0<\delta<1$ and $0\leq\rho<1$. Put
$t_0=\log(2/\delta)$ and take $T$ large enough that
$t_0+\rho T\leq T$. For
\[
 x\in B=\prod_{i=1}^d
 [0,(\delta/2)e^{-w_i(t_0+\rho T)}],
\]
the vector $g_tu(x)(0,1)=((e^{w_it}x_i)_{i=1}^d,e^{-t})$
has supremum norm at most $\delta/2$ throughout
$[t_0,t_0+\rho T]$. Hence $B\subset E_T(\rho,\delta)$.
Since $\sum_i w_i=1$, comparing the volume of $B$ with
that of a covering rectangle gives
\[
 N_T(E_T(\rho,\delta))
 \geq e^{(d+1)T}\Leb(B)
 =(\delta/2)^d e^{-t_0}e^{(d+1-\rho)T}.
\]
Together with \eqref{eq:cover}, this gives, for
$0<\delta\leq\min(1/2,\delta_0)$,
\[
 d+1-\rho
 \leq\liminf_{T\to\infty}\frac{\log N_T(E_T(\rho,\delta))}{T}
 \leq\limsup_{T\to\infty}\frac{\log N_T(E_T(\rho,\delta))}{T}
 \leq d+1-\rho+\eta.
\]
Letting $\delta\downarrow0$ and then $\eta\downarrow0$
proves \eqref{eq:sharp}.

\medskip\noindent\emph{The endpoint $\rho=1$.}
For $t\geq0$, every nonzero vector $g_tu(x)(-p,q)$
has norm at least $e^{-t}$: if $q\ne0$, this follows
from its last coordinate, and if $q=0$, from $p\ne0$.
Thus, for $0<\delta<1$, we have
$\la(\Lambda_t(x))\geq\delta$ on
$[0,\min(T,\log(1/\delta))]$. Since this interval has
positive length for every $T>0$, we obtain
$E_T(1,\delta)=\varnothing$.
\end{proof}

\subsection{Dimension upper bounds}\label{subsec:dimupper}
\begin{proof}[Proof of the upper bounds in Theorems
\ref{thm:joint} and \ref{thm:moving}]
Fix $0<\rho'<\rho\leq1$ and $0<\eta<\rho'$, and choose
$\delta_0$ as in Theorem~\ref{thm:cover}.
Each rectangle in \eqref{eq:cover} can be covered by at most
$\prod_i\lceil e^{(a_1-a_i)T}\rceil\leq
2^d e^{(da_1-d-1)T}$ cubes of side $r_T=e^{-a_1T}$.
Thus $E_T(\rho',\delta_0)$ is covered by
\begin{equation}\label{eq:cubes}
 O(r_T^{-s_0})\text{ cubes of side }r_T,
 \qquad s_0=d-(\rho'-\eta)/a_1.
\end{equation}

For $n\leq T<n+1$, we have
$|A_{T,\delta_0}(x)-A_{n,\delta_0}(x)|\leq(T-n)/T$.
Hence the time liminf and limsup can be taken over integers.
By \eqref{eq:P} and $\rho'<\rho$,
\[
 \begin{aligned}
 \{P_-\geq\rho\}\cap[0,1]^d
 &\subset\bigcup_{M\geq1}\bigcap_{n\geq M}
 E_n(\rho',\delta_0),\\
 \{P_+\geq\rho\}\cap[0,1]^d
 &\subset\bigcap_{M\geq1}\bigcup_{n\geq M}
 E_n(\rho',\delta_0).
 \end{aligned}
\]

\medskip\noindent\emph{Packing dimension.}
For each fixed $M$, the intersection in the first inclusion
admits the cover \eqref{eq:cubes} at every scale $r_n$ with
$n\geq M$. Since $r_{n+1}/r_n=e^{-a_1}$, its upper box
dimension is at most $s_0$. By countable stability of
packing dimension and $\dim_P\leq\overline{\dim}_B$,
we obtain $\dim_P(\{P_-\geq\rho\}\cap[0,1]^d)\leq s_0$.

\medskip\noindent\emph{Hausdorff dimension.}
For $s>s_0$, the covers \eqref{eq:cubes} of the sets
$E_n(\rho',\delta_0)$, $n\geq M$, have total $s$-cost
$O(\sum_{n\geq M}r_n^{s-s_0})\to0$ as $M\to\infty$.
The second inclusion therefore gives
$\dim_H(\{P_+\geq\rho\}\cap[0,1]^d)\leq s_0$.

Since $u(k)\Z^{d+1}=\Z^{d+1}$ for $k\in\Z^d$,
the trajectories are invariant under integer translations
of $x$. By countable stability, the bounds extend to $\R^d$.
Letting $\eta\downarrow0$ and $\rho'\uparrow\rho$ gives
\begin{equation}\label{eq:upperdims}
 \dim_P\{P_-\geq\rho\}\leq d-\frac{\rho}{a_1},
 \qquad
 \dim_H\{P_+\geq\rho\}\leq d-\frac{\rho}{a_1}.
\end{equation}
For $\rho=0$, both bounds are immediate.
Taking $\rho=\alpha$ and $\rho=\beta$, respectively,
proves the upper bounds in Theorem~\ref{thm:joint}.

\medskip\noindent\emph{Duality and moving thresholds.}
For every unimodular lattice $\Lambda\subset\R^{d+1}$,
\begin{equation}\label{eq:dual}
 \la(\Lambda)\leq C_d\ls(\Lambda)^{1/d},
 \qquad
 \ls(\Lambda)\leq C_d\la(\Lambda)^{1/d}.
\end{equation}
Indeed, let $v$ be a shortest vector of $\Lambda^*$.
Since $v$ is primitive, there is $z\in\Lambda$ with
$v\cdot z=1$, which extends a basis of $\Lambda\cap v^\perp$
to a basis of $\Lambda$. As the distance from $z$ to
$v^\perp$ is $1/\|v\|_2$, unimodularity gives
$\covol(\Lambda\cap v^\perp)=\|v\|_2$.
Minkowski's theorem in $v^\perp$ yields
$\la(\Lambda)\ll_d\|v\|_2^{1/d}\ll_d\ls(\Lambda)^{1/d}$.
Applying this to $\Lambda^*$ gives the second inequality.

By \eqref{eq:dual}, the occupation average for either
shortest-vector length at threshold $\delta$ is bounded by
that for the other at threshold $C_d\delta^{1/d}$.
Taking time liminf and limsup and then letting
$\delta\downarrow0$, we see that the escape proportions
in \eqref{eq:P} are unchanged when computed using $\ls$.

For every $\delta>0$, choose $t_\delta$ such that
$e^{-\psi(t)}\leq\delta$ for $t\geq t_\delta$.
For $\ell=\la,\ls$, the moving-threshold occupation average
is bounded by the corresponding fixed-threshold average
at $\delta$, plus $t_\delta/T$. Taking time liminf and
limsup and then letting $\delta\downarrow0$ gives
\begin{equation}\label{eq:movingupper}
 P_\pm^{\psi,\ell}(x)\leq P_\pm(x)
 \qquad(\ell=\la,\ls).
\end{equation}
Thus $E_\psi^\ell(\alpha,\beta)\subset
\{P_-\geq\alpha\}\cap\{P_+\geq\beta\}$,
and \eqref{eq:upperdims} gives the upper bounds in
Theorem~\ref{thm:moving}.
\end{proof}

\subsection{Counting approximations at two scales}\label{subsec:count}
Fix $0<\varepsilon<e^{-1}$. For $Q\geq1$ and primitive
$v=(p,q)\in\Z^d\times\N$, put
\[
 B_v(Q)=\{x\in[0,1]^d: |qx_i-p_i|\leq(\varepsilon/Q)^{w_i}
                         \text{ for all }i\},
 \qquad
 U(Q)=\bigcup_{\substack{v=(p,q)\text{ primitive}\\q\leq Q}}B_v(Q).
\]
For $x\in U(Q)$, call $v$ minimal at $(x,Q)$ if it has
the least denominator among the primitive vectors with
$q\leq Q$ and $x\in B_v(Q)$. Since $\sum_i w_i=1$,
we have $\Leb(B_v(Q))\leq2^d\varepsilon/(Qq^d)$.

For $R\geq1$, we have $B_{v'}(RQ)\subset B_{v'}(Q)$.
To count the rectangles with denominators between $Q$ and $RQ$,
put
\[
 C_v(Q,R)=\{v'=(p',q')\text{ primitive}:
 Q<q'\leq RQ,\ B_{v'}(RQ)\cap B_v(Q)\neq\varnothing\}.
\]
The following lemma extends \cite[Lemma A.1]{YZ},
which treats the case $R=\varepsilon^{-1}$.

\begin{lemma}\label{lem:count}
If $v=(p,q)$ is minimal at $(x,Q)$ for some $x$,
then for every $R\geq1$,
\begin{equation}\label{eq:count}
 \sum_{v'\in C_v(Q,R)}(q')^{-d}
 \ll_d (1+\log R+\varepsilon R)q^{-d}.
\end{equation}
\end{lemma}

\begin{proof}
Fix $x$ at which $v$ is minimal. Set $N=Q/q$,
$\widehat v=p/q$, $A_s=\diag(s^{w_1},\ldots,s^{w_d})$,
and $\Gamma=A_{Q/\varepsilon}(\Z^d+\Z\widehat v)$.

\medskip\noindent\emph{Covolume and separation.}
Since $v$ is primitive, $\widehat v$ has order $q$
modulo $\Z^d$. Thus $\Z^d+\Z\widehat v$ has covolume
$1/q$, and $\det A_s=s$ gives
$\covol(\Gamma)=N/\varepsilon$.

We claim that every nonzero vector of $\Gamma$ has
supremum norm at least $1/2$. Otherwise, there exists
$z=b'-b\widehat v\ne0$, with $b'\in\Z^d$ and $b\in\Z$,
such that $|z_i|<\tfrac12(\varepsilon/Q)^{w_i}$ for all $i$.
Reducing $b$ modulo $q$, adjusting $b'$ and changing
signs if necessary, we may assume $0\leq b\leq q/2$.
If $b=0$, then $z$ is a nonzero integer vector of norm
less than one, a contradiction. If $b>0$, then
\[
 |bx_i-b'_i|
 \leq(b/q)|qx_i-p_i|+|z_i|
 <(\varepsilon/Q)^{w_i}.
\]
Dividing $(b',b)$ by its common divisor gives a primitive
approximation at scale $Q$ with smaller denominator than
$q$, contradicting minimality.

\medskip\noindent\emph{Lattice points in a cube.}
For $K\geq1$, we claim that
\begin{equation}\label{eq:latticecount}
 \#(\Gamma\cap[-3K,3K]^d)
 \ll_d K^{d-1}+\frac{\varepsilon}{N}K^d.
\end{equation}
If the points span a space of dimension $r<d$, the
separation bound and a volume comparison in their span
give $O_d(K^r)$ points.

Otherwise, choose $b_1,\ldots,b_d$ among these points
maximizing $|\det(b_1,\ldots,b_d)|$. By Cramer's rule
and maximality, every point of $\Gamma\cap[-3K,3K]^d$
has coordinates in $[-1,1]$ in this basis.
Each coset of $\Gamma_0=\sum_i\Z b_i$ therefore contains
at most $3^d$ such points. The number of cosets is
\[
 [\Gamma:\Gamma_0]
 =\frac{|\det(b_1,\ldots,b_d)|}{\covol(\Gamma)}
 \ll_d\frac{\varepsilon K^d}{N},
\]
which proves \eqref{eq:latticecount}.

\medskip\noindent\emph{Denominator ranges.}
For $K\geq N$, consider $v'\in C_v(Q,R)$ with
$Kq\leq q'<2Kq$. Taking
$x'\in B_v(Q)\cap B_{v'}(RQ)$, we obtain
\[
 \begin{aligned}
 (Q/\varepsilon)^{w_i}|p'_i-q'\widehat v_i|
 &\leq (Q/\varepsilon)^{w_i}
 \left(|p'_i-q'x'_i|+\frac{q'}q|qx'_i-p_i|\right)\\
 &\leq R^{-w_i}+q'/q\leq3K.
 \end{aligned}
\]
Thus $A_{Q/\varepsilon}(p'-q'\widehat v)$ belongs to
$\Gamma\cap[-3K,3K]^d$.

If two pairs give the same rescaled difference, then
$(q'-q'')\widehat v\in\Z^d$, so $q'\equiv q''\pmod q$.
There are at most $K+1\leq2K$ such denominators in
$[Kq,2Kq)$, each determining the numerator uniquely.
Since $(q')^{-d}\leq(Kq)^{-d}$, estimate
\eqref{eq:latticecount} gives
\[
 \sum_{\substack{v'\in C_v(Q,R)\\Kq\leq q'<2Kq}}
 (q')^{-d}
 \ll_d q^{-d}\left(1+\frac{\varepsilon K}{N}\right).
\]
Taking $K=2^jN$ for $0\leq j\leq\lfloor\log_2 R\rfloor$
covers the entire range $Q<q'\leq RQ$. Summing over these
ranges and using
$\sum_{j=0}^{\lfloor\log_2 R\rfloor}2^j\leq2R$
proves \eqref{eq:count}.
\end{proof}

\subsection{Approximations at prescribed scales}
Fix $L>1$, put $\varepsilon=e^{-L}$ and $Q_j=e^{jL}$,
and for $J\subset\{1,\ldots,n\}$ let
$F_J=\bigcap_{j\in J}U(Q_j)$, with $F_\varnothing=[0,1]^d$.

\begin{lemma}\label{lem:scales}
There is $\theta_L=O_d(L^{-1}\log(1+L))$ such that
for every $J\subset\{1,\ldots,n\}$,
\begin{equation}\label{eq:scales}
 \Leb(F_J)\ll_d e^{-|J|L+\theta_L nL}.
\end{equation}
\end{lemma}

\begin{proof}
Suppose $J=\{j_1<\cdots<j_m\}$ is nonempty. For
$1\leq\ell\leq m$, put
$H_\ell=\bigcap_{r=1}^{\ell}U(Q_{j_r})$ and let
$\mathcal A_\ell$ consist of the primitive vectors
$v=(p,q)$ with $q\leq Q_{j_\ell}$ such that
$B_v(Q_{j_\ell})\cap H_\ell\ne\varnothing$.
Set $W_\ell=\sum_{v\in\mathcal A_\ell}q^{-d}$.
By the rectangle volume bound,
$\Leb(H_\ell)\leq2^d\varepsilon W_\ell/Q_{j_\ell}$.

Since every nonempty rectangle has $0\leq p_i\leq q$,
there are at most $(q+1)^d$ possible numerators for
each denominator $q$. Thus
\[
 W_1\leq\sum_{1\leq q\leq Q_{j_1}}(q+1)^dq^{-d}
 \leq2^dQ_{j_1}.
\]

For $\ell<m$, set $Q=Q_{j_\ell}$ and
$R=Q_{j_{\ell+1}}/Q$. If $v'\in\mathcal A_{\ell+1}$
has $q'\leq Q$, then $v'\in\mathcal A_\ell$, since
$B_{v'}(RQ)\subset B_{v'}(Q)$ and
$H_{\ell+1}\subset H_\ell$.
These vectors contribute at most $W_\ell$ to $W_{\ell+1}$.

For each $v'\in\mathcal A_{\ell+1}$ with $q'>Q$,
take $x\in B_{v'}(RQ)\cap H_{\ell+1}$ and choose
$v$ minimal at $(x,Q)$. Then $v\in\mathcal A_\ell$
and $v'\in C_v(Q,R)$. Summing \eqref{eq:count} over
the vectors in $\mathcal A_\ell$ that are minimal
at some $x\in H_\ell$, and adding the contribution
from $q'\leq Q$, gives
\[
 W_{\ell+1}\ll_d(1+\log R+\varepsilon R)W_\ell.
\]
Consequently,
\[
 \frac{W_{\ell+1}}{RQ}
 \ll_d\left(\frac{1+\log R}{R}+\varepsilon\right)
       \frac{W_\ell}{Q}
 \ll_d(1+L)e^{-L}\frac{W_\ell}{Q},
\]
since $R\geq e^L$ and $(1+\log R)/R$ is decreasing
on $[1,\infty)$.

Iterating this estimate and using $W_1/Q_{j_1}\leq2^d$,
we obtain, for a suitable $C_d\geq1$,
\[
 \Leb(F_J)
 \leq2^{2d}e^{-L}[C_d(1+L)e^{-L}]^{m-1}
 \leq2^{2d}e^{-mL+\theta_L nL},
\]
where $\theta_L=L^{-1}\log(C_d(1+L))$.
The case $J=\varnothing$ is immediate.
\end{proof}

\subsection{Proof of the occupation estimate}\label{subsec:occupationproof}
\begin{proof}[Proof of Proposition \ref{prop:upper}]
Choose $L>1$ so that $\theta_L+(\log 2)/L<\eta$, with
$\theta_L$ as in Lemma~\ref{lem:scales}, and set $\delta_*=e^{-2L}$.
As above, put $Q_j=e^{jL}$ and $\varepsilon=e^{-L}$.

Suppose $x\in[0,1]^d$ and $\la(\Lambda_t(x))<\delta_*$
for some $t\in[(j-1)L,jL]$. Choose a primitive vector
$(p,q)\in\Z^d\times\Z$ such that
$\|g_tu(x)(-p,q)\|_\infty<\delta_*$.
Since $q=0$ would imply that the norm is at least one,
we may assume $q>0$ by changing signs. Then
$q<\delta_*e^t\leq Q_j$ and
\[
 |qx_i-p_i|<\delta_*e^{-w_it}
 \leq e^{-2L-w_i(j-1)L}
 \leq(\varepsilon/Q_j)^{w_i},
\]
where the last inequality follows from $w_i\leq1$.
Thus a visit to the $\delta_*$-cusp in the $j$th block
implies $x\in U(Q_j)$.

Put $n=\lceil T/L\rceil$. For $x\in E_T(\rho,\delta_*)$,
let $J$ index the blocks containing a cusp visit during
$[0,T]$. Since each block contributes at most $L$ to the
occupation time, we have $|J|L\geq\rho T$. Hence
\[
 E_T(\rho,\delta_*)\subset
 \bigcup_{\substack{J\subset\{1,\ldots,n\}\\|J|L\geq\rho T}}
 F_J.
\]
By Lemma~\ref{lem:scales} and $n\leq T/L+1$,
\[
 \Leb(E_T(\rho,\delta_*))
 \ll_d 2^n e^{-\rho T+\theta_L nL}
 \ll_{d,L} e^{(-\rho+\eta)T}.
\]
Since $L$ depends only on $d$ and $\eta$, monotonicity
in $\delta$ gives \eqref{eq:occupation} with a constant
$C$ independent of $T$, $\rho$ and $\delta$.
\end{proof}

\section{Lower bounds and proofs of the corollaries}\label{sec:lower}

We obtain both dimension lower bounds from a mass estimate
for a probability measure on a compact set of parameters
with the prescribed escape proportions.

\subsection{The construction and mass estimate}
Write $B(z,r)$ for the Euclidean ball of radius $r$ centered
at $z$. In the construction, $S(T)$ denotes the total time
assigned to cusp segments up to time $T$.

\begin{proposition}[Construction and mass estimate]\label{prop:lower}
Fix $0\leq\alpha\leq\beta\leq1$ and a function $\psi$ satisfying
\eqref{eq:psi}. There exist a nonempty compact set $F\subset\R^d$,
a probability measure $\mu$ with $\mu(F)=1$, and a nondecreasing
$1$-Lipschitz function $S:[0,\infty)\to[0,\infty)$ with $S(0)=0$,
such that
\begin{equation}\label{eq:F}
 F\subset\big(E(\alpha,\beta)\cap E_\psi^{\la}(\alpha,\beta)
              \cap E_\psi^{\ls}(\alpha,\beta)\big)\setminus\Sing(w),
\end{equation}
\begin{equation}\label{eq:S}
 \liminf_{T\to\infty}\frac{S(T)}T=\alpha,\qquad
 \limsup_{T\to\infty}\frac{S(T)}T=\beta,
\end{equation}
and
\begin{equation}\label{eq:mass}
 \mu(B(z,e^{-t}))\leq\exp\big(-dt+S(t/a_1)+o(t)\big)
 \qquad(t\to\infty),
\end{equation}
uniformly in $z\in\R^d$.
\end{proposition}

Section~\ref{sec:segments} constructs orbit segments with
compact endpoints, which are concatenated in
Section~\ref{sec:concat} to obtain $F$ and $S$ satisfying
\eqref{eq:F} and \eqref{eq:S}.
Section~\ref{sec:mass} constructs $\mu$ and proves \eqref{eq:mass}.
The key observation is that the volume cost of a cusp segment
affects the mass estimate only when the first coordinate is
restricted. For a ball of radius $e^{-t}$, such restrictions
are imposed only up to flow time $t/a_1$, giving rise to
the term $S(t/a_1)$ in \eqref{eq:mass}.

\subsection{Dimension lower bounds}
\begin{proof}[Proof of the lower bounds in Theorems
\ref{thm:joint} and \ref{thm:moving}]
Let $F,\mu,S$ be as in Proposition~\ref{prop:lower}.
By \eqref{eq:S},
\[
 \liminf_{t\to\infty}\frac{S(t/a_1)}t=\frac{\alpha}{a_1},
 \qquad
 \limsup_{t\to\infty}\frac{S(t/a_1)}t=\frac{\beta}{a_1}.
\]

\smallskip\noindent\emph{Hausdorff dimension.}
For $0<s<d-\beta/a_1$, estimate \eqref{eq:mass} gives
$\mu(B(z,e^{-t}))\leq e^{-st}$ for all sufficiently large
$t$, uniformly in $z$. By the mass distribution principle,
$\dim_H F\geq s$. Letting $s\uparrow d-\beta/a_1$ gives
$\dim_H F\geq d-\beta/a_1$.

\smallskip\noindent\emph{Packing dimension.}
For $0<s<d-\alpha/a_1$, choose $t_k\to\infty$ such that
$S(t_k/a_1)/t_k\to\alpha/a_1$. By \eqref{eq:mass},
$\mu(B(z,e^{-t_k}))\leq e^{-st_k}$ for all sufficiently
large $k$, uniformly in $z$.

Since $\mu(F)=1$, every countable cover of $F$ by bounded
sets contains a member $A$ with $\mu^*(F\cap A)=m>0$,
where $\mu^*$ denotes the outer measure induced by $\mu$.
Any cover of $A$ by $N$ balls of radius $e^{-t_k}$ satisfies
$m\leq Ne^{-st_k}$. Hence the upper box dimension of $A$
is at least $s$. By the countable-cover characterization
of packing dimension, $\dim_P F\geq s$. Letting
$s\uparrow d-\alpha/a_1$ gives $\dim_P F\geq d-\alpha/a_1$.

The inclusion \eqref{eq:F} gives the required lower bounds
in both theorems.
\end{proof}

\subsection{Proofs of the corollaries}

\begin{proof}[Proof of Corollary \ref{cor:marg}]
Fix $\rho\in[0,1]$. All sets in the lower-proportion row,
with or without removing $\Sing(w)$, contain
$E(\rho,\rho)\setminus\Sing(w)$ and are contained in
$\{P_-\geq\rho\}$. By Theorem~\ref{thm:joint} and
\eqref{eq:upperdims}, their Hausdorff dimension is at least
$d-\rho/a_1$ and their packing dimension is at most
$d-\rho/a_1$. Since $\dim_H\leq\dim_P$, both dimensions
equal $d-\rho/a_1$.

For the upper-proportion row, the inclusions between
$E(\rho,\rho)\setminus\Sing(w)$ and $\{P_+\geq\rho\}$
give Hausdorff dimension $d-\rho/a_1$ by the same argument.
All these sets contain $E(0,\rho)\setminus\Sing(w)$,
which has full packing dimension by Theorem~\ref{thm:joint}.

Taking $\rho=1$ gives both dimensions of $\Sing_{\mathrm{av}}(w)$
and $\Sing_{\mathrm{av}}(w)\setminus\Sing(w)$.
Since $\Sing(w)\subset\Sing_{\mathrm{av}}(w)$,
\eqref{eq:known} gives
\[
 d-\frac1{a_1}=\dim_H\Sing(w)\leq\dim_P\Sing(w)
 \leq\dim_P\Sing_{\mathrm{av}}(w)=d-\frac1{a_1}.\qedhere
\]
\end{proof}

\begin{proof}[Proof of Corollary \ref{cor:dual}]
The coordinate permutation preserves the supremum norm, so
$\la(\widetilde\Lambda_t(x))=\ls(\Lambda_t(x))$.
By \eqref{eq:dual}, the primal and dual trajectories have the
same divergent parameters and the same fixed-threshold escape
proportions. Thus Theorem~\ref{thm:joint} and
Corollary~\ref{cor:marg} give the fixed-threshold spectra.
The moving-threshold spectra follow directly from
Theorem~\ref{thm:moving} with $\ell=\ls$.
\end{proof}

\begin{proof}[Proof of Corollary \ref{cor:inhom}]
By \cite[Theorem~1.3]{KKL} with weights $(w,(1))$,
$x\in\mathcal B_w$ if and only if, for every $\varepsilon>0$,
the indices $j$ admitting a solution to \eqref{eq:sing}
at $Q=2^j$ with strict inequalities have density one.

Put $h=\log 2$. By the coordinate formula following
\eqref{eq:sing}, the inequality $\la(\Lambda_{jh}(x))<\delta$
gives such an approximation at $Q=2^j$ whenever
$0<\delta\leq\min(1,\min_i\varepsilon^{w_i})$.
Conversely, given $\delta>0$, choose an integer $k\geq1$
with $2^{-k}<\delta$ and $\varepsilon>0$ such that
$(2^k\varepsilon)^{w_i}<\delta$ for every $i$.
Then a strict approximation at $Q=2^{j-k}$ gives
$\la(\Lambda_{jh}(x))<\delta$.
Since a fixed shift preserves density one, we conclude that
$x\in\mathcal B_w$ if and only if, for every $\delta>0$,
the set $\{j\in\N:\la(\Lambda_{jh}(x))<\delta\}$ has density one.

For $jh\leq t\leq(j+1)h$, the operator norms of
$g_{t-jh}$ and its inverse are at most two. Hence
\[
 \tfrac12\la(\Lambda_{jh}(x))
 \leq\la(\Lambda_t(x))
 \leq2\la(\Lambda_{jh}(x)).
\]
It follows that the density-one condition for every threshold
is equivalent to $A_{Nh,\delta}(x)\to1$ for every $\delta>0$.
Since the time averages at $Nh$ and $T\in[Nh,(N+1)h]$
differ by at most $h/T$, this is equivalent to $P_-(x)=1$.
Thus $\mathcal B_w=\Sing_{\mathrm{av}}(w)$, and the dimension
claims follow from Corollary~\ref{cor:marg}.
\end{proof}

\section{Orbit segments with compact endpoints}\label{sec:segments}

We construct two types of orbit segments with endpoints in a
fixed compact set: cusp segments with parameter volume of order
$e^{-L}$ and free segments with uniformly positive parameter
volume and small cusp occupation. To obtain compact endpoints,
we apply quantitative nondivergence to the dual action
\begin{equation}\label{eq:dualaction}
 (g_tu(y)\Lambda)^*=g_t^{-1}u(y)^{-T}\Lambda^*,\qquad
 g_t^{-1}u(y)^{-T}(p,q)
 =\big((e^{-w_it}p_i)_{i=1}^d,e^t(q-p\cdot y)\big).
\end{equation}

\subsection{The orbit-segment proposition}\label{subsec:segmentprop}
Choose $r_0>0$ so that $u(y)^T$ and $u(y)^{-T}$ have
supremum-norm operator norms at most two on
$Q_0=[-r_0,r_0]^d$, and set $Q_1=\tfrac12Q_0$.
For $0<\kappa<1/4$, put
$K=\{\Lambda\in X:\ls(\Lambda)\geq\kappa\}$,
which is compact by Mahler's criterion and contains $\Z^{d+1}$.

\begin{proposition}[Cusp and free segments]\label{prop:segments}
For a suitable $\kappa>0$, there exist positive constants
$L_0,c,C_0,\gamma,M,M'$ such that for every $\Lambda\in K$
and $L\geq L_0$, there are measurable sets
$S_L(\Lambda),G_L(\Lambda)\subset Q_1$ with the following
properties:
\begin{enumerate}
\item $\ls(g_Lu(y)\Lambda)\geq2\kappa$ for every
$y\in S_L(\Lambda)\cup G_L(\Lambda)$.

\item $\Leb(S_L(\Lambda))\geq ce^{-L}$, and there is a
primitive vector $v=(p,q)\in\Lambda^*$ with
$p_1\geq M^{-1}$ and $\|v\|_2\leq M$ such that every
$y\in S_L(\Lambda)$ satisfies
$e^{-L}\leq q-p\cdot y\leq2e^{-L}$ and
\begin{equation}\label{eq:cusp}
 \ls(g_tu(y)\Lambda)\leq M'(e^{-w_dt}+e^{t-L})
 \qquad(0\leq t\leq L).
\end{equation}

\item $\Leb(G_L(\Lambda))\geq c$, and for every
$y\in G_L(\Lambda)$,
\begin{equation}\label{eq:free}
 \frac1L\int_0^L\ls(g_tu(y)\Lambda)^{-\gamma}\,dt\leq C_0.
\end{equation}
\end{enumerate}
For each fixed $L$, the sets $S_L(\Lambda)$ and $G_L(\Lambda)$
can be chosen to have Borel graphs in $K\times\R^d$.
\end{proposition}

The endpoint threshold $2\kappa$ ensures that the endpoints
remain in $K$ under the perturbations arising in
Section~\ref{sec:concat}. The main difficulty for cusp segments
is to obtain compact endpoints despite restricting the parameters
to a thin slab. To apply quantitative nondivergence on this slab,
we first establish lower bounds for the exterior powers of the
dual action.

\subsection{Quantitative nondivergence}
A subgroup $\Gamma$ of a lattice $\Delta$ is primitive if
$\Gamma=\Delta\cap\operatorname{span}_{\R}\Gamma$.
For a basis $v_1,\ldots,v_r$ of $\Gamma$, the wedge
$v_\Gamma=v_1\wedge\cdots\wedge v_r$ is defined up to sign,
and $\|v_\Gamma\|_2$ equals the covolume of $\Gamma$ in its span.

\begin{lemma}\label{lem:qnd}
Let $B\subset\R^d$ be a ball, $\Delta$ a unimodular lattice in
$\R^{d+1}$, and $h:\R^d\to\mathrm{SL}_{d+1}(\R)$ a map whose
exterior matrices $\bigwedge^r h(y)$ have affine entries for
$1\leq r\leq d+1$. Suppose that for some $0<b\leq1$ and every
nonzero primitive subgroup $\Gamma\subset\Delta$ of rank $r$,
\begin{equation}\label{eq:qndhyp}
 \sup_{y\in B}\|(\bigwedge^r h(y))v_\Gamma\|_2\geq b.
\end{equation}
Then there is a constant $C$ depending only on $d$ such that
\begin{equation}\label{eq:qnd}
 \Leb\{y\in B:\la(h(y)\Delta)<\epsilon\}
 \leq C(\epsilon/b)\Leb(B)\qquad(0<\epsilon\leq b).
\end{equation}
\end{lemma}

\begin{proof}
Write $\Delta=M_\Delta\Z^{d+1}$ and apply
\cite[Theorem~5.2]{KM} on $B$ to the map
$y\mapsto h(y)M_\Delta$, which is defined on the required
enlargement $3^{d+1}B$. The subgroup functions in the theorem
are $f_\Gamma(y)=\|(\bigwedge^r h(y))v_\Gamma\|_\infty$.

To verify goodness, let $D$ be a ball of radius $R$ and
$S=\sup_D f_\Gamma$. Choose an affine coordinate
$f(y)=a\cdot y+c$ with $\sup_D|f|=S$.
If $\{f_\Gamma<\epsilon\}$ meets $D$ and $\epsilon<S/2$,
the oscillation of $f$ on $D$ is at least $S/2$.
Thus $2R\|a\|_2\geq S/2$. Since the sublevel set lies
in the slab $|f(y)|<\epsilon$, we obtain
\[
 \Leb\{y\in D:f_\Gamma(y)<\epsilon\}
 \ll_d R^{d-1}\frac{\epsilon}{\|a\|_2}
 \ll_d\frac{\epsilon}{S}\Leb(D).
\]
The estimate is immediate in the remaining cases, proving
uniform $(C_d,1)$-goodness.

For each fixed $y$, only finitely many primitive subgroups
have bounded $f_\Gamma(y)$, since their wedges belong to
discrete exterior lattices and determine the subgroups
up to the choice of sign. Finally, by equivalence of norms,
\eqref{eq:qndhyp} gives $\sup_B f_\Gamma\geq\rho=c_db$,
where $c_d>0$ is chosen so that $\rho\leq1/(d+1)$.
The theorem gives \eqref{eq:qnd} for $\epsilon\leq\rho$,
and the remaining range $\rho<\epsilon\leq b$ follows
from the trivial bound after enlarging $C$.
\end{proof}

Fix $0<\kappa<1/4$ so that $2C\kappa\leq1/4$, with $C$
as in Lemma~\ref{lem:qnd}. Thus whenever \eqref{eq:qndhyp}
holds with $b=1$, at least three quarters of the parameter
ball give endpoints with shortest-vector length at least
$2\kappa$. Since the full-rank primitive subgroup has
covolume one under the action of $h(y)$, it suffices to
verify \eqref{eq:qndhyp} for ranks $1\leq r\leq d$.

We also use the following consequence of compactness:
\begin{equation}\label{eq:compactwedge}
 \inf_{\Lambda\in K}\ \inf_{0\ne z\in\bigwedge^r\Lambda^*}
 \|z\|_2>0\qquad(1\leq r\leq d).
\end{equation}
Indeed, by compactness and continuous local choices of
basis matrices, each $\Lambda^*$ with $\Lambda\in K$
has a basis matrix $M$ satisfying
$\|M^{-1}\|_{2\to2}\leq C_K$ for a uniform $C_K$.
For $0\ne z\in\bigwedge^r\Lambda^*$, the vector
$(\bigwedge^r M^{-1})z$ is a nonzero vector with integer
coordinates in the standard exterior basis. Hence
$1\leq\|(\bigwedge^r M^{-1})z\|_2\leq C_K^r\|z\|_2$,
which proves \eqref{eq:compactwedge}.

\subsection{Expansion in exterior powers}\label{subsec:exterior}
Put $V=\R^d\times\{0\}$ and $e=e_{d+1}$. For
$z\in\bigwedge^r\R^{d+1}$ with $1\leq r\leq d$, write
\[
 (\bigwedge^r u(y)^{-T})z=A_z+e\wedge F_z(y),\qquad
 A_z\in\bigwedge^r V,\quad F_z(y)\in\bigwedge^{r-1}V.
\]
Since $u(y)^{-T}e_i=e_i-y_i e$ for $i\leq d$ and
$u(y)^{-T}e=e$, all terms of degree at least two in $y$
vanish in the exterior expansion. Thus $A_z$ is independent
of $y$, while $F_z(y)$ is affine in $y$ and linear in $z$.

In particular, the exterior matrices of $g_t^{-1}u(y)^{-T}$
have affine entries, and this property is preserved under
affine changes of parameter. In rank $d+1$, the exterior
action is the identity.

For $1\leq r\leq d$, the operator $\bigwedge^r g_t^{-1}$
multiplies each basis wedge
$e\wedge e_{i_1}\wedge\cdots\wedge e_{i_{r-1}}$
by $\exp((1-\sum_{j=1}^{r-1}w_{i_j})t)$.
Since the weights sum to one and at least one weight is
omitted, this factor is at least $e^{w_dt}$ for $t\geq0$.
The diagonal action preserves the two orthogonal summands,
so
\begin{equation}\label{eq:expand}
 \|(\bigwedge^r(g_t^{-1}u(y)^{-T}))z\|_2
 \geq e^{w_dt}\|F_z(y)\|_2\qquad(t\geq0).
\end{equation}

For free segments, the parameters vary over a fixed ball;
for cusp segments, they lie near a hyperplane. The following
lemma controls the expanding component in both cases.

\begin{lemma}\label{lem:expand}
Let $B_1\subset\R^d$ and $U\subset\R^{d-1}$ be fixed balls
of positive radius centered at zero. For every
$z\in\bigwedge^r\R^{d+1}$ with $1\leq r\leq d$,
\begin{equation}\label{eq:ball-expand}
 \sup_{y\in B_1}\|F_z(y)\|_2\gg\|z\|_2.
\end{equation}
For $v=(p,q)$ with $p_1\ne0$, parametrize the hyperplane
$p\cdot y=q$ by
$y_v(y')=((q-\sum_{i=2}^d p_i y_i)/p_1,y')$,
where $y'=(y_2,\ldots,y_d)$. Then
\begin{equation}\label{eq:plane-expand}
 \sup_{y'\in U}\|F_z(y_v(y'))\|_2\gg
 \begin{cases}
 \dist(z,\R v),&r=1,\\
 \|z\|_2,&2\leq r\leq d,
 \end{cases}
\end{equation}
uniformly for $v$ whose ratios $|q/p_1|$ and
$|p_i/p_1|$ ($i\geq2$) are bounded by a fixed constant.
\end{lemma}

\begin{proof}
Write $\ell_y(P,Q)=P\cdot y-Q$ and $H_y=\ker\ell_y$.
Since $u(y)^{-T}$ maps $H_y$ onto $V$, we have
$F_z(y)=0$ if and only if $z\in\bigwedge^r H_y$.

If $y_1,\ldots,y_m$ are affinely independent, then the forms
$\ell_{y_1},\ldots,\ell_{y_m}$ are linearly independent.
Extend them to a basis of the dual space and let
$b_1,\ldots,b_{d+1}$ be the corresponding dual basis.
Since $H_{y_j}$ is spanned by the $b_i$ with $i\ne j$,
the intersection of the spaces $\bigwedge^r H_{y_j}$
is spanned by the basis wedges formed from
$b_{m+1},\ldots,b_{d+1}$. Hence
\[
 \{z:F_z(y_j)=0\text{ for all }j\}
 =\bigwedge^r\left(\bigcap_{j=1}^m H_{y_j}\right).
\]

For \eqref{eq:ball-expand}, choose $d+1$ affinely independent
points $y_j$ in $B_1$. Then $\bigcap_j H_{y_j}=\{0\}$,
so $\max_j\|F_z(y_j)\|_2$ has a positive minimum on
the unit sphere. This proves \eqref{eq:ball-expand}
by homogeneity.

For \eqref{eq:plane-expand}, fix $d$ affinely independent
points $y'_j$ in $U$. Their images $y_j=y_v(y'_j)$ are
affinely independent and lie on $p\cdot y=q$.
Thus the $d$ independent forms $\ell_{y_j}$ vanish on $v$,
and $\bigcap_j H_{y_j}=\R v$. It follows that
$G_v(z):=\max_j\|F_z(y_v(y'_j))\|_2$ vanishes precisely
on $\R v$ for $r=1$ and only at zero for $r\geq2$.

Normalizing $v$ by $p_1$ leaves both $y_v$ and $\R v$
unchanged and places $v$ in a fixed compact box.
By continuity and compactness, $G_v(z)$ has a uniform
positive lower bound for unit vectors $z$, with the
additional restriction $z\perp v$ when $r=1$.
Since in rank one $G_v(z)$ depends only on the orthogonal
projection of $z$ onto $v^\perp$, homogeneity gives
\eqref{eq:plane-expand}.
\end{proof}

\subsection{Free segments}
\noindent\emph{Proof of Proposition~\ref{prop:segments}, free segments.}
Fix a ball $B_1$ centered at zero with $\overline B_1\subset Q_1$.
We seek parameters in $B_1$ satisfying both \eqref{eq:free} and the
endpoint condition (1). We show that each condition holds on at least
three quarters of $B_1$.

Set $h_t(y)=g_t^{-1}u(y)^{-T}$. By the exterior decomposition
above, the exterior matrices of $h_t(y)$ have affine entries.
For every primitive subgroup wedge $z$ of $\Lambda^*$ of rank
$1\leq r\leq d$, combining \eqref{eq:expand},
\eqref{eq:ball-expand} and \eqref{eq:compactwedge} gives
\[
 \sup_{y\in B_1}\|(\bigwedge^r h_t(y))z\|_2
 \gg e^{w_dt}\|z\|_2
 \gg e^{w_dt},
\]
uniformly in $\Lambda\in K$. Thus \eqref{eq:qndhyp} holds
with a fixed $0<b\leq1$ for all $t\geq0$ and with $b=1$ for all
sufficiently large $t$. Applying Lemma~\ref{lem:qnd} with
$\Delta=\Lambda^*$ and the fixed $b$ gives
\begin{equation}\label{eq:freeqnd}
 \frac{\Leb\{y\in B_1:\ls(g_tu(y)\Lambda)<\epsilon\}}
 {\Leb(B_1)}
 \ll \epsilon\qquad(0<\epsilon\leq1),
\end{equation}
uniformly in $t\geq0$ and $\Lambda\in K$, where for
$\epsilon>b$ we use the trivial bound $1\leq\epsilon/b$.

Fix $0<\gamma<1$ and let $m_1$ denote normalized Lebesgue
measure on $B_1$. For $f_t(y)=\ls(g_tu(y)\Lambda)^{-\gamma}$,
\eqref{eq:freeqnd} gives
$m_1\{f_t>s\}\ll s^{-1/\gamma}$ for $s\geq1$.
Since $\gamma<1$, integration of the tail yields
$\int_{B_1}f_t\,dm_1\leq C_1$, uniformly in $t$ and $\Lambda$.
By Tonelli's theorem,
\[
 \int_{B_1}\frac1L\int_0^L f_t(y)\,dt\,dm_1(y)\leq C_1.
\]
Taking $C_0=4C_1$, Markov's inequality gives \eqref{eq:free}
on at least three quarters of $B_1$.

For sufficiently large $L$, \eqref{eq:qndhyp} holds with $b=1$
at time $L$. Hence \eqref{eq:qnd} gives
\[
 m_1\{y\in B_1:\ls(g_Lu(y)\Lambda)<2\kappa\}
 \leq 2C\kappa\leq\tfrac14.
\]
Let $G_L(\Lambda)$ consist of the parameters in $B_1$
satisfying both \eqref{eq:free} and the endpoint condition.
Then $\Leb(G_L(\Lambda))\geq\tfrac12\Leb(B_1)$.

For fixed $L$, the endpoint length and the time average
in \eqref{eq:free} are continuous in $(\Lambda,y)$, by joint
continuity and positivity of the shortest-vector length on
$[0,L]\times K\times\overline B_1$. Thus the graph of
$G_L$ is Borel.

\subsection{Cusp segments}
\noindent\emph{Proof of Proposition~\ref{prop:segments}, cusp segments.}
We choose a primitive dual vector $v=(p,q)$ and restrict the
parameters to a slab where $q-p\cdot y\asymp e^{-L}$.
By \eqref{eq:dualaction}, this keeps $v$ short during most
of the segment. We then use quantitative nondivergence
to obtain compact endpoints on a fixed proportion of the slab.

\medskip\noindent\emph{Choice of vector.}
Choose a primitive $v=(p,q)\in\Lambda^*$ in the open cone
\begin{equation}\label{eq:cone}
 p_1>0,\qquad |q/p_1|<r_0/16,\qquad
 |p_i/p_1|<1/(16d)\quad(i\geq2).
\end{equation}
Let $M_\Lambda$ be a basis matrix of $\Lambda^*$. The inverse
image of the cone under $M_\Lambda$ contains a nonzero rational
vector, hence a primitive integer vector $m$.
With $m$ fixed and the basis chosen continuously near $\Lambda$,
the vector $M_\Lambda m$ remains in the cone on a neighborhood
of $\Lambda$.
By shrinking these neighborhoods and taking a finite cover of
$K$, we obtain a uniform $M$ such that $v$ can be chosen with
$p_1\geq M^{-1}$ and $\|v\|_2\leq M$.
Choosing the vector from the first neighborhood containing
$\Lambda$ in this finite cover makes the choice Borel.

\medskip\noindent\emph{Parametrization of the slab.}
Writing $y'=(y_2,\ldots,y_d)$ and $s=e^L(q-p\cdot y)$, we obtain
the affine parametrization
\begin{equation}\label{eq:slab}
 y_L(y',s)=
 \left(\frac{q-\sum_{i=2}^d p_i y_i-e^{-L}s}{p_1},y'\right).
\end{equation}
Let $B_0$ be the ball centered at $(0,3/2)$ in
$\R^{d-1}\times\R$ of fixed radius
$r_B<\min(r_0/8,1/4)$. On $B_0$, we have $1<s<2$ and
$\|y'\|_\infty<r_0/8$. By \eqref{eq:cone},
\[
 |(y_L)_1|\leq r_0/16+r_0/128+2Me^{-L}<r_0/2
\]
for all sufficiently large $L$. Thus $y_L(B_0)\subset Q_1$.
The map $y_L$ has absolute Jacobian $e^{-L}/p_1$.

For $y=y_L(y',s)$, formula \eqref{eq:dualaction} gives
\[
 g_t^{-1}u(y)^{-T}v
 =\big((e^{-w_it}p_i)_{i=1}^d,e^{t-L}s\big).
\]
Since $\|v\|_2\leq M$ and $1<s<2$, this proves
\eqref{eq:cusp} throughout $y_L(B_0)$ with
$M'=\max\{M,2\}$.

\medskip\noindent\emph{Nondivergence at the endpoint.}
Set $h_L(y',s)=g_L^{-1}u(y_L(y',s))^{-T}$.
We verify \eqref{eq:qndhyp} on the fixed ball $B_0$ with
$b=1$ and $\Delta=\Lambda^*$. The exterior matrices of $h_L$
have affine entries by Section~\ref{subsec:exterior},
since $y_L$ is affine. By Lemma~\ref{lem:expand}, the line
$\R v$ is the only rank-one direction for which variation along
the hyperplane does not yield expansion. For this direction,
the endpoint norm is controlled instead by the transverse
parameter $s$.

To apply \eqref{eq:plane-expand}, note that
$y_v(y')=y_L(y',0)$. Let $U$ be the ball centered at zero
of radius $r_B/2$ in $\R^{d-1}$ and put
$s_\pm=3/2\pm r_B/2$. For every $y'\in U$, both
$(y',s_\pm)$ belong to $B_0$. Since $F_z(y_L(y',s))$
is affine in $s$, its value at $s=0$ is a fixed linear
combination of its values at $s_-$ and $s_+$. Hence
\[
 \sup_{y'\in U}\|F_z(y_v(y'))\|_2
 \ll\sup_{(y',s)\in B_0}\|F_z(y_L(y',s))\|_2.
\]
Combining this with \eqref{eq:plane-expand} and
\eqref{eq:expand} gives
\begin{equation}\label{eq:slabexpand}
 \sup_{(y',s)\in B_0}
 \|(\bigwedge^r h_L(y',s))z\|_2
 \gg e^{w_dL}
 \begin{cases}
 \dist(z,\R v),&r=1,\\
 \|z\|_2,&2\leq r\leq d,
 \end{cases}
\end{equation}
uniformly in $\Lambda\in K$ by \eqref{eq:cone}.

For primitive subgroup wedges of rank $2\leq r\leq d$,
the factor $\|z\|_2$ is uniformly bounded below by
\eqref{eq:compactwedge}. In rank one, if $z\notin\R v$,
then $z\wedge v$ is a nonzero vector of
$\bigwedge^2\Lambda^*$, so \eqref{eq:compactwedge} and
$\|v\|_2\leq M$ give
$\dist(z,\R v)=\|z\wedge v\|_2/\|v\|_2\gg1$.
Thus in both cases the supremum in \eqref{eq:slabexpand}
is at least one for all sufficiently large $L$.

Since $v$ is primitive, the only rank-one primitive subgroup
contained in $\R v$ is $\Z v$. The last coordinate of
$h_L(y',s)v$ is $s>1$.
The full-rank primitive subgroup has covolume one.
Hence \eqref{eq:qndhyp} holds with $b=1$ for every
nonzero primitive subgroup, uniformly in $\Lambda\in K$,
for all sufficiently large $L$.

By Lemma~\ref{lem:qnd} and the choice of $\kappa$, the set
\[
 B_0^{\rm good}(\Lambda)=
 \{(y',s)\in B_0:
 \la(h_L(y',s)\Lambda^*)\geq2\kappa\}
\]
has measure at least $3\Leb(B_0)/4$.
Set $S_L(\Lambda)=y_L(B_0^{\rm good}(\Lambda))$.
By the Jacobian formula and $p_1\leq M$,
\[
 \Leb(S_L(\Lambda))
 \geq\frac{3\Leb(B_0)}{4M}e^{-L}.
\]
By construction, every $y\in S_L(\Lambda)$ satisfies
the endpoint condition, the slab condition and
\eqref{eq:cusp}.

For fixed $L$, the graph of $S_L$ is Borel, since
membership is determined by the conditions
$(y',e^L(q-p\cdot y))\in B_0$ and
$\ls(g_Lu(y)\Lambda)\geq2\kappa$, and $v=(p,q)$
was chosen Borel in $\Lambda$.
Taking common constants $c>0$ and $L_0$ for both
constructions completes the proof of
Proposition~\ref{prop:segments}.
\hfill\qedsymbol

\section{Concatenating orbit segments}\label{sec:concat}
Fix $0\leq\alpha\leq\beta\leq1$ and $\psi$ satisfying \eqref{eq:psi}.

\subsection{A schedule of cusp and free blocks}
Given lengths $L_j\geq L_0$, put $T_0=0$ and
$T_n=\sum_{j=1}^n L_j$. Label the $j$th block
$[T_{j-1},T_j]$ by $\sigma_j=1$ for a cusp segment and
$\sigma_j=0$ for a free segment, and put
$S_n=\sum_{j=1}^n\sigma_j L_j$, with $S_0=0$.

We choose the block lengths to tend to infinity so that the
transition periods are negligible, while keeping each block
short compared with the elapsed time to control the escape
proportions at intermediate times. The lengths must also
dominate the prescribed cusp depth on each block.

\begin{lemma}\label{lem:schedule}
There exist $L_j\geq L_0$ and $\sigma_j\in\{0,1\}$ such that
\begin{gather}
 L_j\to\infty,\qquad L_{n+1}/T_n\to0,\qquad
 n/T_n\to0,\label{eq:lengths}\\
 \liminf_{n\to\infty}S_n/T_n=\alpha,\qquad
 \limsup_{n\to\infty}S_n/T_n=\beta,\label{eq:ratios}\\
 \sup_{T_{j-1}\leq t\leq T_j}\psi(t)=o(L_j)
 \qquad(j\to\infty).\label{eq:depths}
\end{gather}
\end{lemma}

\begin{proof}
\emph{Block lengths.}
Let $h(T)=\sup_{t\geq T}\psi(t)/t$. By \eqref{eq:psi},
$h(T)$ is finite for sufficiently large $T$ and tends to zero.
Choose $L_1\geq L_0$ with $h(L_1)<\infty$ and, for $j\geq2$, set
\[
 L_j=\max\{L_0,\sqrt{T_{j-1}},
                 T_{j-1}\sqrt{h(T_{j-1})}\}.
\]
Since $T_j\to\infty$ and $h(T_j)\to0$, we have
$L_j\to\infty$ and $L_j/T_{j-1}\to0$. In particular,
$T_n/n\to\infty$, proving \eqref{eq:lengths}.
Writing $T=T_{j-1}$, we also have
\[
 \frac{\sup_{T\leq t\leq T+L_j}\psi(t)}{L_j}
 \leq h(T)\left(\frac{T}{L_j}+1\right)
 \leq\sqrt{h(T)}+h(T)\to0,
\]
which gives \eqref{eq:depths}.

\smallskip\noindent\emph{Block labels.}
Choose $0=n_0<n_1<\cdots$ such that
$T_{n_{k-1}}/T_{n_k}\to0$. For $n_{k-1}<j\leq n_k$,
set $r_j=\alpha$ if $k$ is odd and $r_j=\beta$ otherwise.
Put $R_n=\sum_{j=1}^n r_jL_j$, with $R_0=0$.
Then $R_n/T_n\in[\alpha,\beta]$ and
\[
 \left|\frac{R_{n_k}}{T_{n_k}}-r_{n_k}\right|
 \leq(\beta-\alpha)\frac{T_{n_{k-1}}}{T_{n_k}}\to0.
\]
Thus $R_n/T_n$ has lower and upper limits $\alpha$ and
$\beta$, respectively.

Choose $\sigma_j=1$ if $S_{j-1}\leq R_{j-1}$ and
$\sigma_j=0$ otherwise. Since
\[
 S_j-R_j=S_{j-1}-R_{j-1}+(\sigma_j-r_j)L_j,
\]
the increment has sign opposite to the preceding discrepancy
whenever both are nonzero. Hence
\[
 |S_j-R_j|\leq\max\{|S_{j-1}-R_{j-1}|,L_j\}.
\]
By induction, $|S_n-R_n|\leq\max_{1\leq j\leq n}L_j=o(T_n)$,
where the last equality follows from $L_j/T_{j-1}\to0$
and $T_{j-1}\leq T_n$ for $2\leq j\leq n$.
This proves \eqref{eq:ratios}.
\end{proof}

\subsection{Construction of the limiting parameters}\label{subsec:limits}
Enlarge $L_0$ so that $e^{-a_d L_0}\leq1/2$, and fix a schedule
from Lemma~\ref{lem:schedule}. Set $\sigma(t)=\sigma_j$ on
$[T_{j-1},T_j)$ and $S(T)=\int_0^T\sigma(t)\,dt$.
Then $S$ is nondecreasing and $1$-Lipschitz, with $S(0)=0$
and $S(T_n)=S_n$.

For any measurable $f:[0,\infty)\to[0,1]$ and
$T_n\leq T\leq T_{n+1}$ with $n\geq1$, we have
\[
 \left|\frac1T\int_0^T f(t)\,dt
 -\frac1{T_n}\int_0^{T_n}f(t)\,dt\right|
 \leq\frac{T-T_n}{T}\leq\frac{L_{n+1}}{T_n}.
\]
By \eqref{eq:lengths}, the time liminf and limsup of these
averages can therefore be taken along $(T_n)$.
Applying this to $f=\sigma$ and using \eqref{eq:ratios}
gives \eqref{eq:S}.

\smallskip\noindent\emph{Successive choices.}
For each $\Lambda\in K$, put
\[
 H_j(\Lambda)=
 \begin{cases}
 S_{L_j}(\Lambda),&\sigma_j=1,\\
 G_{L_j}(\Lambda),&\sigma_j=0.
 \end{cases}
\]
By Proposition~\ref{prop:segments}, each $H_j$ has positive
measure and a Borel graph.
Starting with $x_0=0$, suppose that
$\Lambda=\Lambda_{T_{j-1}}(x_{j-1})\in K$.
Choose $y_j\in H_j(\Lambda)$ and set
\begin{equation}\label{eq:increment}
 x_j=x_{j-1}+D_{T_{j-1}}^{-1}y_j.
\end{equation}
By \eqref{eq:D},
\begin{equation}\label{eq:segment}
 \Lambda_{T_{j-1}+s}(x_j)=g_su(y_j)\Lambda
 \qquad(0\leq s\leq L_j).
\end{equation}
In particular, Proposition~\ref{prop:segments}(1) gives
$\ls(\Lambda_{T_j}(x_j))\geq2\kappa$, so the recursion
continues in $K$. We call the resulting sequences of
increments admissible.

\smallskip\noindent\emph{Passage to the limit.}
Since $y_k\in Q_1$ and $e^{-a_iL_0}\leq1/2$,
the increments are summable in every coordinate.
Thus $x=\lim_j x_j$ exists, and
\begin{equation}\label{eq:tail}
 |x_i-x_{j,i}|
 \leq\frac{r_0}{2}\sum_{k=j+1}^\infty e^{-a_iT_{k-1}}
 \leq r_0e^{-a_iT_j}
 \qquad(1\leq i\leq d,\ j\geq0).
\end{equation}
The same estimate holds for arbitrary sequences of increments
in $Q_1$.

For $0\leq t\leq T_j$, \eqref{eq:tail} gives
$z=D_t(x-x_j)\in Q_0$, and \eqref{eq:D} gives
$\Lambda_t(x)^*=u(z)^{-T}\Lambda_t(x_j)^*$.
By the operator norm bounds in
Section~\ref{subsec:segmentprop},
\[
 \tfrac12\ls(\Lambda_t(x_j))
 \leq\ls(\Lambda_t(x))
 \leq2\ls(\Lambda_t(x_j))
 \qquad(0\leq t\leq T_j).
\]
Combining this with \eqref{eq:segment} and
Proposition~\ref{prop:segments}, we obtain
\begin{align}
 \ls(\Lambda_{T_j}(x))&\geq\kappa
    &&\text{for all }j,\label{eq:return}\\
 \ls(\Lambda_{T_{j-1}+s}(x))
    &\leq2M'(e^{-w_ds}+e^{s-L_j})
    &&\text{if }\sigma_j=1,\ 0\leq s\leq L_j,
    \label{eq:limitcusp}\\
 \frac1{L_j}\int_{T_{j-1}}^{T_j}
    \ls(\Lambda_t(x))^{-\gamma}\,dt
    &\leq2^\gamma C_0
    &&\text{if }\sigma_j=0.\label{eq:limitfree}
\end{align}

Let $F$ be the closure of the set of admissible limits.
By construction and \eqref{eq:tail}, $F$ is a nonempty
compact subset of $Q_0$. The estimates
\eqref{eq:return}--\eqref{eq:limitfree} extend to $F$,
since $\ls(\Lambda_t(x))$ is positive and jointly
continuous in $(t,x)$, and each block average is
continuous in $x$ by integration over a compact time interval.

\subsection{Escape proportions}
Fix $x\in F$.

\smallskip\noindent\emph{Fixed thresholds.}
The cusp blocks contribute at most $S_n$ to the occupation
time, while on the free blocks the inequality
$\mathbf1_{\{s<\delta\}}\leq\delta^\gamma s^{-\gamma}$
and \eqref{eq:limitfree} give
\begin{equation}\label{eq:fixedoccup}
 \frac1{T_n}\int_0^{T_n}
 \mathbf1_{\{\ls(\Lambda_t(x))<\delta\}}\,dt
 \leq\frac{S_n}{T_n}+2^\gamma C_0\delta^\gamma.
\end{equation}

\smallskip\noindent\emph{Moving threshold.}
For $j\geq2$, put $b_j=\sup_{[T_{j-1},T_j]}\psi$,
which is finite by the choice of $L_1$ and satisfies
$b_j=o(L_j)$ by \eqref{eq:depths}. Choose $C_*>0$ such that
$w_d C_*\geq d$ and $4M'e^{-w_d C_*}<C_d^{-d}$,
where $C_d\geq1$ is the constant in \eqref{eq:dual}.
Set $\tau_j=C_*(1+b_j)$.

On a cusp block, for $\tau_j<s<L_j-\tau_j$,
\eqref{eq:limitcusp} and $w_d\leq1$ give
\[
 \ls(\Lambda_{T_{j-1}+s}(x))
 \leq4M'e^{-w_d\tau_j}<C_d^{-d}e^{-db_j}.
\]
By \eqref{eq:dual}, both shortest-vector lengths are then
less than $e^{-b_j}\leq e^{-\psi(T_{j-1}+s)}$.
Thus each cusp block with $j\geq2$ contributes at least
$L_j-2\tau_j$ to the moving-threshold occupation time.
Since $\tau_j=o(L_j)$, we have
$L_1+2\sum_{j=2}^n\tau_j=o(T_n)$, and hence
\begin{equation}\label{eq:movoccup}
 A_{T_n}^{\psi,\ell}(x)\geq\frac{S_n}{T_n}-o(1)
 \qquad(\ell=\la,\ls),
\end{equation}
uniformly in $x\in F$.

\smallskip\noindent\emph{Identification of the limits.}
As in Section~\ref{subsec:limits}, the time liminf and
limsup can be taken along $(T_n)$. By the equality of
the primal and dual escape proportions,
\eqref{eq:fixedoccup} and \eqref{eq:ratios} give
$P_-(x)\leq\alpha$ and $P_+(x)\leq\beta$ upon letting
$\delta\downarrow0$. Combining \eqref{eq:movoccup}
with \eqref{eq:ratios} and \eqref{eq:movingupper} gives
\[
 \alpha\leq P_-^{\psi,\ell}(x)\leq P_-(x)\leq\alpha,
 \qquad
 \beta\leq P_+^{\psi,\ell}(x)\leq P_+(x)\leq\beta
 \qquad(\ell=\la,\ls).
\]
Finally, by \eqref{eq:return}, the trajectory returns
to $K$ at every $T_j$, so $x\notin\Sing(w)$.
This proves \eqref{eq:F}.

\section{The mass estimate}\label{sec:mass}
\noindent\emph{Completion of the proof of Proposition~\ref{prop:lower}.}
We construct a probability measure on $F$ by choosing each
increment according to normalized Lebesgue measure on its
admissible set, and establish the mass estimate \eqref{eq:mass}.

\subsection{Conditional distributions}
For $j\geq1$ and $\Lambda\in K$, define
\[
 \nu_j(\Lambda,A)=
 \frac{\Leb(A\cap H_j(\Lambda))}{\Leb(H_j(\Lambda))}
 \qquad(A\subset Q_1\text{ Borel}).
\]
By Proposition~\ref{prop:segments}, the denominator is positive
and the Borel graph of $H_j$ ensures that both integrals are
Borel functions of $\Lambda$. Extend $\nu_j$ to a Borel
probability kernel on $X$ by setting $\nu_j(\Lambda,\cdot)=\delta_0$
for $\Lambda\notin K$.

Given $y_1,\ldots,y_{j-1}$, define the conditional distribution
of $y_j$ to be
$\nu_j(\Lambda_{T_{j-1}}(x_{j-1}),\cdot)$,
where $x_{j-1}$ is given by \eqref{eq:increment}.
Since $x_{j-1}$ depends continuously on the preceding increments,
these are Borel transition kernels. By the Ionescu--Tulcea theorem,
they define a probability measure $\PP$ on $\Omega=Q_1^{\N}$.
Let $\mathcal F_j$ be the sigma-algebra generated by the first
$j$ coordinates, with $\mathcal F_0$ trivial.

Since the initial lattice belongs to $K$ and each conditional
distribution is concentrated on the corresponding admissible set,
\eqref{eq:segment} and Proposition~\ref{prop:segments}(1) imply
inductively that $\PP$-almost every sequence is admissible.
By \eqref{eq:tail}, the continuous maps $x_j$ converge uniformly
on $\Omega$ to a continuous limit map $x$.
The pushforward measure $\mu=x_*\PP$ therefore satisfies
$\mu(F)=1$. The argument does not require distinct admissible
sequences to have distinct limits.

On a cusp block of length $L$, normalization of Lebesgue measure
costs a factor of order $e^L$. If the first coordinate is
unrestricted, integration in that coordinate cancels this factor.
Since the first coordinate expands at rate $a_1$, this is the key
to obtaining the sharp dimension loss.

\begin{lemma}\label{lem:conditional}
Fix $C_2>0$. Let $j\geq1$, $\Lambda\in K$, and
$I\subset\{1,\ldots,d\}$. For $i\in I$, let $J_i$ be intervals
of length at most $C_2e^{-a_i L_j}$. Then
\begin{equation}\label{eq:conditional}
 \nu_j\bigl(\Lambda,\{y\in Q_1:y_i\in J_i\ (i\in I)\}\bigr)
 \leq C_3\exp\left(-L_j\sum_{i\in I}a_i
                    +\sigma_j L_j\mathbf1_{\{1\in I\}}\right),
\end{equation}
where $C_3\geq1$ depends only on $C_2$ and the fixed constants of
the construction.
\end{lemma}

\begin{proof}
Set $L=L_j$ and $A_I=\{y\in Q_1:y_i\in J_i\ (i\in I)\}$.
Since $\Leb(A_I)\leq r_0^{d-|I|}\prod_{i\in I}|J_i|$
and $\Leb(G_L(\Lambda))\geq c$, on a free block we have
$\nu_j(\Lambda,A_I)\ll\prod_{i\in I}|J_i|$.

On a cusp block, $\Leb(S_L(\Lambda))\geq ce^{-L}$.
By Proposition~\ref{prop:segments}(2), for fixed
$y_2,\ldots,y_d$, the admissible values of $y_1$ lie
in an interval of length $e^{-L}/p_1\leq Me^{-L}$.
Thus, if $1\notin I$, integration over these sections gives
$\Leb(A_I\cap S_L(\Lambda))\ll e^{-L}\prod_{i\in I}|J_i|$.
If $1\in I$, we simply use
$\Leb(A_I\cap S_L(\Lambda))\leq\Leb(A_I)$.
Dividing by $\Leb(S_L(\Lambda))$ gives
\[
 \nu_j(\Lambda,A_I)
 \ll e^{L\mathbf1_{\{1\in I\}}}\prod_{i\in I}|J_i|.
\]
Combining the free and cusp estimates and using
$|J_i|\leq C_2e^{-a_iL}$ gives \eqref{eq:conditional}.
\end{proof}

\subsection{Mass of a Euclidean ball}
Fix $z\in\R^d$ and $t>0$. For each coordinate $i$, we
retain the restrictions on the increments up to the last
stage at which the tail scale $e^{-a_iT_j}$ is at least
the ball radius $e^{-t}$. Put
\[
 n_i=\max\{j\geq0:a_iT_j\leq t\},\qquad
 I_j=\{i:j\leq n_i\}\quad(1\leq j\leq n_d).
\]
Since $a_1\geq\cdots\geq a_d$, we have
$n_1\leq\cdots\leq n_d$.

\smallskip\noindent\emph{Restrictions on the increments.}
If $x\in B(z,e^{-t})$, then for $i\in I_j$,
\eqref{eq:tail} gives
$|x_{j,i}-z_i|\leq(1+r_0)e^{-a_iT_j}$.
By \eqref{eq:increment}, this implies
\[
 |y_{j,i}-e^{a_iT_{j-1}}(z_i-x_{j-1,i})|
 \leq(1+r_0)e^{-a_iL_j}.
\]
Let $A_j\in\mathcal F_j$ be the event that these restrictions
hold for all $i\in I_j$. Then
$\{x\in B(z,e^{-t})\}\subset\bigcap_{j=1}^{n_d}A_j$.

\smallskip\noindent\emph{Multiplying the conditional bounds.}
The interval centers are $\mathcal F_{j-1}$-measurable,
and the starting lattice belongs to $K$ almost surely.
Thus Lemma~\ref{lem:conditional}, with $C_2=2(1+r_0)$,
gives almost surely
\[
 \PP(A_j\mid\mathcal F_{j-1})
 \leq C_3\exp\left(-L_j\sum_{i\in I_j}a_i
             +\sigma_jL_j\mathbf1_{\{1\in I_j\}}\right)
 =:b_j.
\]
Since $\bigcap_{k<j}A_k\in\mathcal F_{j-1}$, we have
\[
 \PP\left(\bigcap_{k\leq j}A_k\right)
 =\E\left[\mathbf1_{\cap_{k<j}A_k}
          \PP(A_j\mid\mathcal F_{j-1})\right]
 \leq b_j\PP\left(\bigcap_{k<j}A_k\right).
\]
Iterating and using the definition of $I_j$, we obtain
\[
 \mu(B(z,e^{-t}))\leq\prod_{j=1}^{n_d}b_j
 =C_3^{n_d}\exp\left(-\sum_{i=1}^d a_iT_{n_i}
                     +S_{n_1}\right).
\]

\smallskip\noindent\emph{The error term.}
By maximality of $n_i$ and \eqref{eq:lengths},
\[
 0\leq t-a_iT_{n_i}<a_iL_{n_i+1}=o(t).
\]
Moreover, $n_d=o(t)$ by \eqref{eq:lengths} and
$T_{n_d}\leq t/a_d$. Since $S$ is nondecreasing and
$T_{n_1}\leq t/a_1$, we have $S_{n_1}\leq S(t/a_1)$.
Consequently,
\[
 \mu(B(z,e^{-t}))
 \leq\exp\big(-dt+S(t/a_1)+o(t)\big),
\]
where the error is uniform in $z$. This proves
\eqref{eq:mass} and completes the proof of
Proposition~\ref{prop:lower}.
\hfill\qedsymbol

\end{document}